\documentclass{amsart}
\usepackage{amsfonts}
\usepackage{tikz-cd}
\usepackage{comment}
\usepackage{amsmath, amsthm, amsfonts, amssymb}
\usepackage{mathrsfs}
\usepackage{color}
\usepackage{enumitem}
\usepackage{cite}
\usepackage{hyperref}
\usepackage{comment}
\setlist[enumerate]{label=(\alph*)}

\usepackage[notref, notcite]{showkeys}
\allowdisplaybreaks
\newtheorem{thm}{Theorem}[section]
\newtheorem{lem}{Lemma}[section]
\newtheorem{prop}{Proposition}[section]

\newtheorem{dfn}{Definition}[section]

\begin{document}

\title[A new approach for flag Hardy spaces]{A new approach for flag Hardy spaces}
\author{Chang Li, Yongsheng Han and Fayou Zhao$^\ast$}
\address[Chang Li]{Department of Mathematics, Shanghai University,
Shanghai 200444, P.R. China}
\email{changli@shu.edu.cn}
\address[Yongsheng Han]{Department of Mathematics, Auburn University,
Auburn, AL 36849, USA}
\email{hanyong@auburn.edu}
\address[Fayou Zhao]{Newtouch Center for Mathematics of Shanghai University,  Department of Mathematics, Shanghai University,
Shanghai 200444, P.R. China}
\email{fyzhao@shu.edu.cn}

\thanks{The research was supported by National Natural
Science Foundation of China (Grant No. 11971295).\\ $\ast$ Corresponding author}

\begin{abstract}
Flag singular integrals and the theory of flag Hardy spaces are fundamental components in the study of multi-parameter harmonic analysis. We introduce a new approach to flag Hardy spaces. Our methods rely on the Calder\'{o}n reproducing formula in $L^2(\mathbb{R}^{n+m})$ and on new classes of test functions and their corresponding distribution spaces. We characterize flag Hardy spaces as the collection of all distributions that admit wavelet-type representations. Moreover, the associated norms of flag Hardy spaces coincide with those of classical atomic Hardy spaces.
\end{abstract}


\maketitle

\section{Introduction}
The classical Calder\'{o}n--Zygmund singular integrals and the Hardy--Littlewood maximal operators commute with one-parameter dilations on $\mathbb{R}^{n}$, defined by $\delta \cdot x = (\delta x_1, \ldots, \delta x_n)$ for $\delta > 0$. This theory has been extensively studied and is now well understood; see, for example, the monograph \cite{St}. In contrast, the Zygmund strong maximal function and the product multi-parameter Calder\'{o}n--Zygmund singular integrals commute with multi-parameter dilations on $\mathbb{R}^{n}$, given by $\delta \cdot x = (\delta_1 x_1, \ldots, \delta_n x_n)$ for $\delta = (\delta_1, \ldots, \delta_n) \in \mathbb{R}_{+}^{n}$. The theory of product Calder\'{o}n--Zygmund singular integral operators has been developed by several authors, including Gundy and Stein \cite{GS}, R. Fefferman and Stein \cite{FS}, R. Fefferman \cite{F1, F2, F3}, Chang and R. Fefferman \cite{CF1, CF2, CF3}, Journ\'{e} \cite{J1}, and Pipher \cite{P}. More specifically, R. Fefferman and Stein \cite{FS} established the $L^{p}$ boundedness ($1 < p < \infty$) for product convolution singular integral operators. Journ\'{e} \cite{J1} introduced non-convolution product singular integral operators, proved the product $T1$ theorem, and demonstrated their $L^{\infty} \rightarrow \text{BMO}$ boundedness.
The product Hardy space $H^{p}(\mathbb{R}^{n} \times \mathbb{R}^{m})$ was first introduced by Gundy and Stein \cite{GS}. Chang and R. Fefferman \cite{CF1, CF2, CF3} further developed the atomic decomposition theory and identified the dual space of $H^{1}(\mathbb{R}^{n} \times \mathbb{R}^{m})$ as the product $\text{BMO}(\mathbb{R}^{n} \times \mathbb{R}^{m})$ space. In all these works, the underlying multi-parameter structure is explicit.

If the underlying multi-parameter structure is implicit, rather than explicit, it is a relatively recent achievement. A key example is the flag multi-parameter structure on the Heisenberg group $\mathbb{H}^{n}$, studied by M\"uller,  Ricci and Stein in \cite{MRS} and \cite{MRS2}. In these works, the authors established the $L^p$ boundedness ($1<p<\infty$) of Marcinkiewicz multipliers on $\mathbb{H}^{n}$. This result is notable because, although these multipliers are invariant under a two-parameter group of dilations on $\mathbb{C}^{n}\times\mathbb{R}$, no such two-parameter group of automorphic dilations exists on $\mathbb{H}^{n}$. Furthermore, they demonstrated that a Marcinkiewicz multiplier can be represented as a convolution operator $f\ast K$, where $K$ is a flag convolution kernel. In \cite{NRS}, Nagel, Ricci, and Stein introduced what is perhaps the simplest model of a flag kernel $K(x,y)$ on $\mathbb{R}^n\times\mathbb{R}^m$. It is obtained by projecting a product kernel $\widetilde{K}(x,y,z)$ on $\mathbb{R}^{n+m}\times\mathbb{R}^m$ via
\begin{equation*}
K(x,y)=\int_{\mathbb{R}^{m}} \widetilde{K}(x,y-z,z)\,dz.
\end{equation*}
The singularity of $K$ is concentrated on the flag set $\{(0,0)\}\subset \{(0,y)\}$, which constitutes a more refined singularity structure than the product type singularity $\{(x,0)\}\cup\{(0,y)\}$. As a result, flag singular integrals possess a hybrid regularity that lies between the one-parameter and the pure product cases.
The flag singular integrals defined on Euclidean space have been applied to certain quadratic CR submanifolds of $\mathbb{C}^n$; see \cite{NRS}. For the theory of flag singular integrals on homogeneous groups, we refer to \cite{NRSW1, NRSW2} and \cite{G1, G2, G3} for related work.

At the endpoint estimates, it is natural to expect that Hardy space and $\mathrm{BMO}$ bounds
are available. However, the lack of automorphic dilations underlies the failure of such
multipliers to be in general bounded on the classical Hardy space $H^{1}$ and also precludes
a pure product Hardy space theory on the Heisenberg group.
This was the original motivation in \cite{HLS} to develop a theory of flag Hardy
spaces $H_{flag}^{p}, 0<p\leq 1$ on the Heisenberg group $\mathbb H^n,$ that is, in a
sense `intermediate' between the classical Hardy spaces $H^{p}(\mathbb{H}
^{n})$ and the product Hardy spaces $H_{product}^{p}(\mathbb{C}^{n}\times \mathbb{R})$.

This limitation motivates the development of the Hardy space theory adapted to the flag singular integrals.
In \cite{HLW}, the authors introduced a discrete Littlewood--Paley--Stein framework for flag multi-parameter structures. Their construction is based on a discrete Calder\'{o}n reproducing formula that captures the implicit scaling hierarchy of flag kernels. Through this formula, they derived a square function characterization of flag Hardy spaces $H^p_F$ for all $0<p\leq 1$. This approach avoids atomic decompositions and Journ\'{e}-type geometric covering arguments entirely, and it yields direct proofs of the boundedness of flag singular integrals on $H^p_F$ for all $0 < p < \infty$, and from $H^p_F$ to $L^p$ for $0 < p \leq 1$. Moreover, they established Calder\'{o}n--Zygmund decompositions and interpolation theorems, providing a comprehensive endpoint theory for flag singular integrals. Further developments on flag Hardy spaces can be found in \cite{HLW}.

In this paper, we develop a new approach to establish the flag Hardy spaces. Before state our main results, we begin with recalling the constructions of the above mentioned flag Hardy spaces.

For $x=(x_1,\ldots,x_N)\in\mathbb{R}^N$ and $\alpha=(\alpha_1,\ldots,\alpha_N)\in \mathbb{N}^{N}$ be a multi-index, denote by $x^\alpha := x_1^{\alpha_1}\cdots x_N^{\alpha_N}$. Suppose that $f(x,y,z)$ is a Schwartz function defined on $\mathbb{R}^{n}\times \mathbb{R}^m
\times \mathbb{R}^m$. A function $f(x,y,z)$ is said to be a product test function on $\mathbb{R}^{n+m} \times \mathbb{R}^m$ if it satisfies the following moment vanishing conditions for all multi-indices $\alpha$, $\beta$, $\gamma$ of nonnegative integers:
\[
\int_{\mathbb{R}^{n+m}} f(x,y,z)\, x^{\alpha} y^{\beta} \; dx\,dy = 0, \quad
\int_{\mathbb{R}^m} f(x,y,z)\, z^{\gamma} \; dz = 0 .
\]
The space of all such functions is denoted by $\mathcal{S}_{\infty}(\mathbb{R}^{n+m}\times \mathbb{R}^m)$.
It is endowed with the usual topology of the Schwartz space, i.e., the topology induced by the family of Schwartz seminorms.

\begin{dfn}[\cite{HLW}]
A Schwartz function $ f $ on $ \mathbb{R}^{n}\times\mathbb{R}^{m}$ is said to be a flag test function in $ \mathcal{S}_{F}(\mathbb{R}^{n}\times\mathbb{R}^{m}) $ if it satisfies the partial cancellation conditions
\[
\int_{\mathbb{R}^{m}} f(x, y) y^\alpha \, dy = 0,
\]
for all multi-indices $ \alpha $ and all $ x \in \mathbb{R}^{n} $.
	
The seminorms on $ \mathcal{S}_{F}(\mathbb{R}^{n}\times\mathbb{R}^{m}) $ are the same as the ones on $ \mathcal{S}(\mathbb{R}^{n}\times\mathbb{R}^{m}) $ and these seminorms make $ \mathcal{S}_{F} $ a topological vector space. Let $ \mathcal{S}'_{F}(\mathbb{R}^{n}\times\mathbb{R}^{m}) $ denote the topological dual space of $ \mathcal{S}_{F}(\mathbb{R}^{n}\times\mathbb{R}^{m}) $.
\end{dfn}

Next, we recall the building blocks for the construction used in \cite{HLW}. Let $\psi^{(1)} \in \mathcal{S}(\mathbb{R}^{n}\times\mathbb{R}^{m})$ and $\psi^{(2)} \in \mathcal{S}(\mathbb{R}^m)$ be two radial functions satisfying that their Fourier transforms are supported as follows:
\[
\mathrm{supp}\, \widehat{\psi^{(1)}} \subset \left\{ \xi \in \mathbb{R}^{n+m} : \frac{1}{2} \leq |\xi| \leq 2 \right\}, \quad
\mathrm{supp}\, \widehat{\psi^{(2)}} \subset \left\{ \eta \in \mathbb{R}^m : \frac{1}{2} \leq |\eta| \leq 2 \right\}.
\]
Furthermore, we assume that these functions satisfy the following conditions: for all $(\xi_1, \xi_2) \in \mathbb{R}^n \times \mathbb{R}^m$ with $(\xi_1, \xi_2) \neq (0,0)$,
\begin{equation}\label{con1}
    \sum_{j \in \mathbb{Z}} \bigl| \widehat{\psi^{(1)}}(2^{-j}\xi_1, 2^{-j}\xi_2) \bigr|^2 = 1,
\end{equation}
and for all $\eta \in \mathbb{R}^m$ with $\eta \neq 0$,
\begin{equation}\label{con2}
    \sum_{k \in \mathbb{Z}} \bigl| \widehat{\psi^{(2)}}(2^{-k}\eta) \bigr|^2 = 1.
\end{equation}

The discrete reproducing formula established in \cite{HLW} is given by the following:
\begin{thm}
Define $\psi(x,y) = \psi^{(1)} \ast_2 \psi^{(2)}(x,y) := \int_{\mathbb{R}^m} \psi^{(1)}(x, y-z)\,\psi^{(2)}(z) \,dz$, where $\psi^{(1)}$ and $\psi^{(2)}$ satisfy conditions \eqref{con1} and \eqref{con2}, respectively. For $j,k \in \mathbb{Z}$, set
\[
\psi_j^{(1)}(x,y) = 2^{j(n+m)}\psi^{(1)}(2^j x,\, 2^j y), \qquad
\psi_k^{(2)}(z) = 2^{km}\psi^{(2)}(2^k z),
\]
and let
\begin{align}\label{psi}
\psi_{j,k}(x,y) := \psi_j^{(1)} \ast_2 \psi_k^{(2)}(x,y),
\end{align}
for any $(x,y) \in \mathbb{R}^{n}\times \mathbb{R}^{m}$ and $z \in \mathbb{R}^{m}$. Then
	\begin{equation}\label{eq3}
		f(x,y)=\sum_{j,k} \sum_{I,J}
		|I|\,|J| \; {\psi}_{j,k}(x-x_I,\; y-y_J)\;
		\psi_{j,k}\ast f\,(x_I,\; y_J),
	\end{equation}
	where the series converges in the spaces $L^2(\mathbb{R}^{n+m})$, $\mathcal{S}_F(\mathbb{R}^{n}\times \mathbb{R}^m)$ and its dual $\mathcal{S}'_F(\mathbb{R}^{n}\times \mathbb{R}^m)$. Here and in what follows, $I\subset\mathbb{R}^n$ and $J\subset\mathbb{R}^m$ are dyadic cubes with side lengths $\ell(I)=2^{-j}$ and $\ell(J)=2^{-(k\wedge j)}$ where $k\wedge j=\min\{k,j\}$, and $x_I$, $y_J$ denote the lower--left corners of $I$ and $J$, respectively.
\end{thm}

Based on this discrete reproducing formula, the authors of \cite{HLW} introduced, for $f\in \mathcal{S}'_F$, the discrete Littlewood--Paley--Stein square function
\begin{equation}\label{eq4}
	S_F(f)(x,y)=\Bigl( \sum_{j,k} \sum_{I,J}
	\bigl| \psi_{j,k}\ast f\,(x_I,y_J) \bigr|^2 \,
	\chi_I(x)\,\chi_J(y) \Bigr)^{1/2}
\end{equation}
where $\chi_I(x)$ and $\chi_J(y)$ are indicated functions, respectively.

They proved the following norm equivalence, see \cite[Remark 1.6]{HLW}.
\begin{thm}\label{lem1.2}
	For $1<p<\infty$, there exist constants $C_1,C_2>0$, depending only on $p$, such that
	\[
	C_1\| f \|_{L^p} \leq \| S_F(f) \|_{L^p} \leq C_2\| f \|_{L^p}.
	\]
\end{thm}

Finally, the flag Hardy spaces are defined as follows.
\begin{dfn}
	For $0<p\leq 1$, set
	\[
	H^p_F := H^p_F(\mathbb{R}^n\times \mathbb{R}^m)
	=\bigl\{ f\in \mathcal{S}'_F (\mathbb{R}^{n+m}): S_F(f) \in L^p(\mathbb{R}^{n+m}) \bigr\}.
	\]
	For $f\in H^p_F(\mathbb{R}^n\times \mathbb{R}^m),$ its norm is given by
	\[
	\| f \|_{H_F^p} = \| S_F(f) \|_{L^p}.
	\]
\end{dfn}

It is worth noting that for $0 < p < \infty$, the space $L^2(\mathbb{R}^{n+m}) \cap H_F^p(\mathbb{R}^n\times \mathbb{R}^m)$ is dense in $H_F^p(\mathbb{R}^n\times \mathbb{R}^m)$; that is,
\[
\overline{L^2(\mathbb{R}^{n+m}) \cap H_F^p(\mathbb{R}^n\times \mathbb{R}^m)} = H_F^p(\mathbb{R}^n\times \mathbb{R}^m),
\]
see \cite[Corollary 2.6, p. 561]{HLW}.

The crucial idea of our new approach to the flag Hardy space $H_F^p(\mathbb{R}^n\times \mathbb{R}^m)$ is to provide a new characterization of this closure, $\overline{L^2(\mathbb{R}^{n+m}) \cap H_F^p(\mathbb{R}^n\times \mathbb{R}^m)}$.

To this end, we first apply the discrete reproducing formula \eqref{eq3} to functions $f \in L^2(\mathbb{R}^{n+m})$ only. Precisely, we introduce the following auxiliary space.

\begin{dfn}
For $0 < p \leq 1$, define
\[\mathcal{H}^p_F(\mathbb{R}^n\times \mathbb{R}^m)
:= \bigl\{ f \in L^2 (\mathbb{R}^{n+m}) : S_F(f) \in L^p(\mathbb{R}^{n+m}) \bigr\}.
\]
For $f \in \mathcal{H}^p_F(\mathbb{R}^n\times \mathbb{R}^m)$, its norm is given by
\begin{align}\label{hp1}
\| f \|_{\mathcal{H}_F^p} = \| S_F(f) \|_{L^p}.
\end{align}
\end{dfn}

\begin{dfn} Let $0 < p \leq 1$ and let $\psi_{j,k}$ be as in \eqref{psi}. The function $g\in L^2(\mathbb{R}^{n+m})$ is said to be in $\mathrm{CMO}^p_F(\mathbb{R}^n\times\mathbb{R}^m)$ if
	\begin{equation*}
		\Vert g \Vert_{\mathrm{CMO}^p_F}=
		\sup_{\Omega}\Bigg\lbrace\frac{1}{{\vert \Omega \vert}^{{\frac{2}{p}-1}}}\sum \limits_{j,k}\sum
		\limits_{I\times J\subseteq \Omega}\vert I\vert \vert J\vert
		\vert \psi _{j,k}*g(x_I,y_J)
		\vert ^2 \Bigg\rbrace^{1/2},
	\end{equation*}
	for all open sets $\Omega$ in $\mathbb{R}^n\times \mathbb{R}^m$ with finite measure,  $I$ and $J$ are dyadic cubes  with side lengths $\ell(I)=2^{-j}$ and $\ell(J)=2^{-(k\wedge j)}$. We denote $\mathrm{CMO}_{F}^{p}(\mathbb{R}^n \times \mathbb{R}^m)$ simply by $\mathrm{CMO}_{F}^p$.
\end{dfn}

The following duality estimate is fundamental in our approach.
\begin{thm}\label{thm1.2}
Let $0 < p \leq 1$. Then for $f, g \in L^2(\mathbb{R}^{n+m})$ we have
\begin{equation}\label{eq5}
  |\langle f, g \rangle| \leq C \|f\|_{{\mathcal H}^p_F} \|g\|_{\mathrm{CMO}^p_F},
\end{equation}
where $C$ is a positive constant.
\end{thm}

By Theorem \ref{thm1.2}, any $f\in {\mathcal H}^p_F(\mathbb{R}^n\times \mathbb{R}^m)$ may be regarded as a linear functional on $\mathrm{CMO}_F^p(\mathbb{R}^n\times \mathbb{R}^m)$. This yields a new distribution space $(\mathrm{CMO}_F^p)'(\mathbb{R}^n\times \mathbb{R}^m)$. In order to characterize the closure $\overline{L^2(\mathbb{R}^{n+m}) \cap H_F^p(\mathbb{R}^n\times \mathbb{R}^m)}$, we establish the following result.

\begin{thm}\label{thm1.3}Let $0 < p \leq 1$ and let $\psi_{j,k}$ be as in \eqref{psi}. Let $\{f_n\}_{n=1}^{\infty}$ be a Cauchy sequence in $L^2(\mathbb{R}^{n+m})$ under the $\mathcal{H}_F^p(\mathbb{R}^n\times \mathbb{R}^m)$ norm. Then there exists $f \in (\mathrm{CMO}^p_F)'(\mathbb{R}^n\times \mathbb{R}^m)$ such that for all $g \in \mathrm{CMO}_F^p(\mathbb{R}^n\times \mathbb{R}^m)$, the following three conclusions hold:
\begin{enumerate}
\item $\displaystyle \langle f, g \rangle = \lim_{n \to \infty} \langle f_n, g \rangle$;
\item $\displaystyle \|f\|_{H_F^p} = \lim_{n \to \infty} \|f_n\|_{{\mathcal H}_F^p} < \infty$;
\item $f$ has the following discrete reproducing formula in the distribution sense:
\begin{align*}
\langle f, g \rangle &:=\Big\langle \sum \limits_{j,k}\sum \limits_{I,J}
\vert I\vert \vert J\vert { \psi}_{j,k}(\cdot-x_I, \cdot- y_J)
 \psi _{j,k}*f(x_I, y_J), g \Big\rangle \\
&=\sum \limits_{j,k}\sum \limits_{I,J}
\vert I\vert \vert J\vert { \psi}_{j,k}*g(x_I, y_J)
 \psi _{j,k}*f(x_I, y_J),
\end{align*}
where the series converges absolutely.
\end{enumerate}
\end{thm}

Based on Theorem \ref{thm1.3}, we introduce a new flag Hardy space as follows.

\begin{dfn}\label{def:newfh}
Let $0 < p \leq 1$ and let $\psi_{j,k}$ be as in \eqref{psi}.  The new flag Hardy space $H_{F,new}^p(\mathbb{R}^n\times \mathbb{R}^m)$ is defined by a collection of all distributions $f \in (\mathrm{CMO}^p_F)'(\mathbb{R}^n\times \mathbb{R}^m)$ such that
$$f(x,y)=\sum \limits_{j,k}\sum \limits_{I,J}
\vert I\vert \vert J\vert\lambda_{j,k,I,J}{\psi}_{j,k}(x-x_I, y- y_J),\quad \lambda_{j,k,I,J}\in\mathbb{R}$$
where the series converges in the distribution sense and $\Big\| \Big( \sum \limits_{j,k}\sum \limits_{I,J} |\lambda_{j,k,I,J}|^2 \chi_{I\times J} \Big )^{1/2} \Big\|_{L^p} < \infty$ with side lengths $\ell(I)=2^{-j}$ and $\ell(J)=2^{-(k\wedge j)}.$

If $f \in H_{F,new}^p(\mathbb{R}^n\times \mathbb{R}^m)$, the norm of $f$ is defined by
\[
\|f\|_{H_{F,new}^p} := \inf \Big\{ \Big\| \Big( \sum \limits_{j,k}\sum \limits_{I,J} |\lambda_{j,k,I,J}|^2 \chi_{I\times J} \Big)^{1/2} \Big\|_{L^p} \Big\},
\]
where the infimum is taken over all $f=\sum \limits_{j,k}\sum \limits_{I,J}
\vert I\vert \vert J\vert\lambda_{j,k,I,J}{\psi}_{j,k}(x-x_I, y- y_J)$.
\end{dfn}

We now present the main result in this paper as follows.
\begin{thm}\label{thm1.4}
Let $0 < p \leq 1,$ then
\[
H_{F,new}^p(\mathbb{R}^n\times \mathbb{R}^m) = \overline{L^2(\mathbb{R}^{n+m}) \cap H_F^p(\mathbb{R}^n\times \mathbb{R}^m)}=H^p_F(\mathbb{R}^n\times \mathbb{R}^m).
\]
\end{thm}

Before concluding this section, we note that the flag Hardy spaces introduced in \cite{HLW} are defined within the distributional framework of $\mathcal{S}'_F(\mathbb{R}^n\times \mathbb{R}^m)$, as reflected by the inclusions
\[
\mathcal{S}_F(\mathbb{R}^n\times \mathbb{R}^m)\subset H^p_F(\mathbb{R}^n\times \mathbb{R}^m)\subset \mathcal{S}'_F(\mathbb{R}^n\times \mathbb{R}^m).
\]
In the present work, we employ instead the new distribution space $(\mathrm{CMO}_F^p)'(\mathbb{R}^n\times \mathbb{R}^m)$, which emerges naturally from the discrete wavelet-type composition and yields an equivalent description of $H^p_F(\mathbb{R}^n\times \mathbb{R}^m)$. The corresponding inclusion chain is
\begin{align*}&{  \mathcal{S}}_F
(\mathbb{R}^n\times \mathbb{R}^m)\subset {\mathcal H}^p_F(\mathbb{R}^n\times \mathbb{R}^m)\subset H_{F,new}^p(\mathbb{R}^n\times \mathbb{R}^m)\\
&=H^p_F(\mathbb{R}^n\times \mathbb{R}^m)\subset (\mathrm{CMO}_F^p)'(\mathbb{R}^n\times \mathbb{R}^m)\subset {\mathcal{S}}'_F
(\mathbb{R}^n\times \mathbb{R}^m).
\end{align*}

The methodology presented in this work not only clarifies the structure of flag Hardy spaces but also serves as a conceptual bridge that connects and extends the classical theory of Hardy spaces to more intricate multi-parameter contexts.

We give some necessary notation. The notation  $A \lesssim B$ means that $A\leq CB$ where $C$ is a positive constant depending only on non-essential parameters. And $A\sim B$ means that $A\lesssim B$ and $B\lesssim A$. Let $p'$ be the conjugate exponent of $p$ which satisfies $1/p+1/{p'}=1$ for $1<p<\infty$, and $1'=\infty,\ \infty'=1$. Let $\chi_E$ denote the characteristic function of the set $E$.

\section{Proofs of the Main Theorems}
This section is devoted to the proofs of the main results stated in the introduction. We begin with Theorem \ref{thm1.2}.

\begin{proof}[Proof of Theorem \ref{thm1.2}]
Let $f,g\in L^2(\mathbb{R}^{n+m})$. By the discrete reproducing formula \eqref{eq3}, we have
\begin{align*}
|\langle f,g \rangle|&=\Big\vert\Big\langle\sum \limits_{j,k}\sum \limits_{I,J}
\vert I\vert \vert J\vert \psi_{j,k}(\cdot-x_I, \cdot- y_J)
\psi _{j,k}\ast f(x_I, y_J),g\Big\rangle\Big\vert\\
&\leq \sum \limits_{j,k}\sum \limits_{I,J}
\vert I\vert \vert J\vert |\psi_{j,k}*g(x_I, y_J)|
|\psi _{j,k}*f(x_I, y_J)|.
\end{align*}

For any $i\in \mathbb{Z}$, set
$$\Omega_i=\left\{ (x,y)\in\mathbb{R}^n\times\mathbb{R}^m:S_F(f)(x,y)>2^i\right\}$$
and
\begin{align*}
	&\mathcal{B}_i
	=\Big
	\{ I\times J\subset \mathbb{R}^{n}\times\mathbb{R}^m: \text{$I$, $J$ are dyadic cubes  with side lengths $\ell(I)=2^{-j}$ and} \\
	& \text{ $\ell(J)=2^{-(k\wedge j)}$ satisfying}\  \vert(I\times J)\cap \Omega_i\vert>\vert I\times J\vert/2,\
	 \vert(I\times J)\cap \Omega_{i+1}\vert\leq \vert I\times J\vert/2\Big\}.
\end{align*}

By the stopping time argument, each $I\times J$ either is in one and only one $\mathcal{B}_i$ for an $i\in \mathbb{Z}$ or does not belong to $\mathcal{B}_i$ for all $i\in\mathbb{Z}$. In the latter case, we have the following claim.

\textbf{Claim 1:} If $I\times J$ does not belong to $\mathcal{B}_i$ for all $i$, then
$$ \psi _{j,k}*f(x_I, y_J)=0.$$

For $0<p\leq 1$, applying the above claim and the Cauchy--Schwarz inequality yields
\begin{align*}
&\sum \limits_{j,k}\sum \limits_{I,J}
\vert I\vert \vert J\vert |\psi_{j,k}*g(x_I, y_J)|
 |\psi _{j,k}*f(x_I, y_J)|\\
&=\sum_i\sum_{I\times J \in \mathcal{B}_i}
\vert I\vert \vert J\vert |\psi_{j,k}*g(x_I, y_J)|
 |\psi _{j,k}*f(x_I, y_J)|\\
&\leq  \left(\sum_i\left(\frac{1}{|\Omega_i|^{\frac{2}{p}-1}}\sum_{I\times J \in \mathcal{B}_i}
\vert I\vert \vert J\vert |{ \psi}_{j,k}*g(x_I, y_J)|^2\right)^{p/2}\right.\\
&\quad\quad\times |\Omega_i|^{1-\frac{p}{2}}\left.\left(\sum_{I\times J \in \mathcal{B}_i}
\vert I\vert \vert J\vert | \psi _{j,k}*f(x_I, y_J)|^2\right)^{p/2}\right)^{1/p}.
\end{align*}

Let $M_{S}$ be the strong maximal operator defined by
\begin{equation}\label{eqMS}M_{S}f(x)=\sup_{x\in R}\frac{1}{|R|}\int_{R}|f(y)|dy,\end{equation}
where the supremum is taken over the family of all rectangles $R$ with sides parallel to the axes; see \cite{JMZ}. For $i\in\mathbb{Z}$, set
$$\widetilde{\Omega}_i=\left\lbrace (x,y)\in\mathbb{R}^n\times\mathbb{R}^m:M_{S}(\chi_{\Omega_i})(x,y)>1/2\right\rbrace,$$
where $M_{S}$ is the strong maximal operator on $\mathbb{R}^n\times\mathbb{R}^m$.

For any $I\times J \in \mathcal{B}_i$, we have
$$M_S(\chi_{\Omega_i})(x,y)\geq \frac{1}{|I\times J|}\int_{(x,y)\in I\times J}\chi_{\Omega_i}(u,v)dudv=\frac{|(I\times J)\cap \Omega_i|}{|I\times J|}>\frac{1}{2},$$
which implies that if $I\times J\in \mathcal{B}_i$, we have $I\times J\subset \widetilde{\Omega}_i$.
It follows from the $L^2$-boundedenss of the strong
maximal function \cite[Section 5.3]{G} that we have
\begin{align}\label{Om2}
|\widetilde{\Omega}_i|\leq C|\Omega_i|.
\end{align}

With the above estimates, we have
\begin{align*}
&\left(\frac{1}{|\Omega_i|^{\frac{2}{p}-1}}\sum_{I\times J \in \mathcal{B}_i}
\vert I\vert \vert J\vert |{ \psi}_{j,k}*g(x_I, y_J)|^2\right)^{p/2}\\
&\lesssim \left(\frac{1}{|\widetilde{\Omega}_i|^{\frac{2}{p}-1}}\sum_{I\times J \in \widetilde{\Omega}_i}
\vert I\vert \vert J\vert | { \psi}_{j,k}*g(x_I, y_J)|^2\right)^{p/2}\\
&\leq \|g\|_{\mathrm{CMO}_F^p}^p.
\end{align*}

It therefore suffices to prove that
$$\Big(\sum_i|\Omega_i|^{1-\frac{p}{2}}\Big(\sum_{I\times J \in \mathcal{B}_i}
\vert I\vert \vert J\vert | \psi _{j,k}*f(x_I, y_J)|^2\Big)^{p/2}\Big)^{1/p}\lesssim \|f\|_{\mathcal{H}_F^p}.$$

\textbf{Claim 2:} For any $i\in \mathbb{Z}$, the following estimate holds:
$$\sum_{I\times J \in \mathcal{B}_i}
\vert I\vert \vert J\vert | \psi _{j,k}*f(x_I, y_J)|^2\lesssim 2^{2i}|\Omega_i|.$$

For $i\in \mathbb{Z}$, set
\[
E_i=\Omega_i\backslash \Omega_{i+1}.
\]
Then we have
\begin{align}\label{ee}
\Omega_{i}=\bigcup_{k=i}^{\infty}E_{k}.
\end{align}
Using Claim 2, we have
\begin{align*}
&\quad\Big(\sum_i|\Omega_i|^{1-\frac{p}{2}}\Big(\sum_{I\times J \in \mathcal{B}_i}
\vert I\vert \vert J\vert| \psi _{j,k}*f(x_I, y_J)| ^2\Big)^{p/2}\Big)^{1/p}\lesssim \Big(\sum_i 2^{pi} |\Omega_i|\Big)^{1/p}.
\end{align*}

Combining \eqref{ee} with the Chebyshev inequality yields
\begin{align*}
&\Big(\sum_i 2^{pi} |\Omega_i|\Big)^{1/p}
= \Big(\sum_i2^{pi}\sum_{k\geq i}|E_k|\Big)^{1/p}
= \Big(\sum_{k\in\mathbb{Z}}|E_k|\sum_{i\leq k} 2^{pi}\Big)^{1/p}\\
&\sim \Big(\sum_{k\in\mathbb{Z}} 2^{pk}|E_k|\Big)^{1/p}
\lesssim \Big(\int_{\mathbb{R}^n\times\mathbb{R}^m}(S_F(f)(x,y))^p dxdy\Big)^{1/p}
= \|f\|_{\mathcal{H}^p_F},
\end{align*}
where the last step follows from \eqref{hp1}.

We now turn to the proof of these two claims.

\textbf{Proof of Claim 1:} For $f\in L^2(\mathbb{R}^{n+m})$, applying the Chebyshev inequality and Theorem \ref{lem1.2},  we have that
\begin{align*}
|\Omega_i|&=\int_{\lbrace (x,y)\in\mathbb{R}^n \times \mathbb{R}^m:S_F(f)(x,y)>2^i\rbrace}dxdy\\
&\leq \int_{\lbrace (x,y)\in\mathbb{R}^n \times \mathbb{R}^m:S_F(f)(x,y)>2^i\rbrace}\left(\frac{S_F(f)(x,y)}{2^i}\right)^2dxdy\\
&\leq 2^{-2i}\|S_F(f)\|^2_{L^2}\\
&\sim 2^{-2i}\|f\|^2_{L^2}\to 0\ \quad
\text{ as }i\to\infty.
\end{align*}

By the definition of $\mathcal{B}_i$, we have $|(I\times J)\cap \Omega_i|\leq |I\times J|/2$ whenever $I\times J \notin \mathcal{B}_i$ for all $i\in\mathbb{Z}$.
Define
\[
E = \{(x,y)\in\mathbb{R}^n \times \mathbb{R}^m : S_F(f)(x,y)=0\}.
\]
Since
\[
\bigcap_{i\in\mathbb{Z}}\Omega_i^{c}
= \bigcap_{i\in\mathbb{Z}}\{(x,y): S_F(f)(x,y)\leq 2^i\}
= E,
\]
it follows that
\[
|(I\times J)\cap E|
= \lim_{i\to -\infty}|(I\times J)\cap \Omega_i^{c}|
\geq |I\times J|/2
> 0.
\]

Thus there exists a $(x_0,y_0)\in (I\times J)\cap E$, such that
$$0=S_F(f)(x_0,y_0)=\Big(\sum \limits_{j,k}\sum \limits_{I,J} \vert \psi_{j,k}*f(x_I,y_J)\vert^2\chi_I(x_0)\chi_J(y_0)\Big)^{1/2}.$$
This leads to $ \psi _{j,k}*f(x_I, y_J)=0$.

\textbf{Proof of Claim 2:} For any $i\in \mathbb{Z}$, by the definition of $\Omega_i$ and \eqref{Om2}, we have
$$\int_{\widetilde{\Omega}_i \backslash \Omega_{i+1}}\left(S_F(f)(x,y)\right)^{2}dxdy\leq \int_{\widetilde{\Omega}_i }(2^{i+1})^2dxdy\lesssim 2^{2i}|\Omega_i|.$$

On the other hand, by the definition of $S_{F}(f)$, we have
\begin{align*}
&\int_{\widetilde{\Omega}_i \backslash \Omega_{i+1}}\left(S_F(f)(x,y)\right)^{2}dxdy\\
&=\int_{\widetilde{\Omega}_i \backslash \Omega_{i+1}} \sum \limits_{j,k}\sum \limits_{I,J} \vert \psi_{j,k}*f(x_I,y_J)\vert^2\chi_I(x)
\chi_J(y)dxdy\\
&= \sum \limits_{j,k}\sum \limits_{I,J} \vert \psi_{j,k}*f(x_I,y_J)\vert^2|(\widetilde{\Omega}_i \backslash \Omega_{i+1})\cap (I\times J)|\\
&\geq \sum_{I\times J \in \mathcal{B}_i} \vert \psi_{j,k}*f(x_I,y_J)\vert^2|(\widetilde{\Omega}_i \backslash \Omega_{i+1})\cap (I\times J)|.
\end{align*}

Since we have shown that $I\times J\subset \widetilde{\Omega}_i$ whenever $I\times J\in\mathcal{B}_i$, it follows that for such cubes, $\widetilde{\Omega}_i\cap(I\times J)=I\times J$ and $|(I\times J)\cap\Omega_{i+1}|\leq |I\times J|/2$. So we have

$$|(\widetilde{\Omega}_i \backslash \Omega_{i+1})\cap (I\times J)|\geq|\widetilde{\Omega}_i\cap (I\times J)|- |\Omega_{i+1}\cap (I\times J)|\geq |I\times J|/2.$$

Hence we have
$$\int_{\widetilde{\Omega}_i \backslash \Omega_{i+1}}\left(S_F(f)(x,y)\right)^{2}dxdy\geq \frac{1}{2}\sum_{I\times J \in \mathcal{B}_i}|I||J| \vert \psi_{j,k}*f(x_I,y_J)\vert^2.$$
We complete the proof of Claim 2. Hence we finish the proof of Theorem \ref{thm1.2}.
\end{proof}

Before proving Theorem \ref{thm1.3}, the following lemma is needed. For $0<p\leq 1$, since the limitation $f$ is in $(\mathrm{CMO}_{F}^{p})'(\mathbb{R}^n\times\mathbb{R}^m)$, to make the discrete series $$\sum \limits_{j,k}\sum \limits_{I,J}
\vert I\vert \vert J\vert \psi_{j,k}(x-x_I, y- y_J)
 \psi _{j,k}\ast f(x_I, y_J)\quad (x,y)\in \mathbb{R}^n\times\mathbb{R}^m$$ well-defined, we need $\psi_{j,k}(x_{I}-\cdot,y_{J}-\cdot)\in\mathrm{CMO}_{F}^{p}(\mathbb{R}^n\times\mathbb{R}^m)$. 
 \begin{lem}\label{lem:2.1}
   For $0 < p \leq 1$ and any integers $j,k \in \mathbb{Z}$, let $\psi_{j,k}$ be as in \eqref{psi}, $$\psi_{j,k}(x_{I}-\cdot,y_{J}-\cdot)\in\mathrm{CMO}_{F}^{p}(\mathbb{R}^n\times\mathbb{R}^m).$$
 \end{lem}

The proof of this lemma requires the almost orthogonality lemma from \cite[Lemma 2.2]{HLW}.
\begin{lem}[\cite{HLW}]\label{lem:2.2}
 For any integers $j,j',k,k'$, let $I,I'$ and $J,J'$ be dyadic cubes such that $\ell(I)=2^{-j}$, $\ell(I')=2^{-j'}$, $\ell(J)=2^{-(j\wedge k)}$, $\ell(J')=2^{-(j'\wedge k')}$. Let $\psi_{j,k}$ and $\psi_{j',k'}$ be as in \eqref{psi} on $\mathbb{R}^n \times \mathbb{R}^m$. Then for any positive integer $K$, the following estimates hold.
\begin{enumerate}
  \item If $j\geq k$, then
\begin{align*}
&\vert \psi_{j',k'}\ast{ \psi}_{j,k}(x_{I'}-x_I,y_{J'}-y_J)\vert\\
&\lesssim 2^{-(\vert j-{j'}\vert+\vert k-{k'}\vert) K}\cdot {\frac{2^{-j K}}{(2^{-j }+
\vert x_I-x_{I'}\vert )^{n+K}}}\cdot {\frac{2^{-k K}}{(2^{-k }+\vert y_J-y_{J'}\vert)^{m+K}}}.
\end{align*}
\item If $j\leq k,$ then
\begin{align*}
&\vert \psi_{j',k'}\ast { \psi}_{j,k}(x_{I'}-x_I,y_{J'}-y_J)\vert\\
&\lesssim 2^{-(\vert j-{j'}\vert+\vert k-{k'}\vert) K}\cdot
{\frac{2^{-j K}}{(2^{-j }+\vert x_I-x_{I'}\vert )^{n+K}}}\cdot {\frac{2^{-j K}}{(2^{-j }+\vert y_J-y_{J'}\vert )^{m+K}}}.
\end{align*}
\end{enumerate}
\end{lem}

\begin{proof}[Proof of Lemma \ref{lem:2.1}]
For any $j,k\in \mathbb{Z}$, by Plancherel's theorem and the compact support conditions of $\widehat{\psi^{(1)}}$ and $\widehat{\psi^{(2)}}$, one has
\begin{align*}
&\|\psi_{j,k}(x_I - \cdot, y_J - \cdot)\|_{L^2}^2 \\
&= \int_{\mathbb{R}^n \times \mathbb{R}^m} |\psi_{j,k}(x, y)|^2 dxdy \\
&= \int_{\mathbb{R}^n \times \mathbb{R}^m} \left|\widehat{\psi^{(1)}}(2^{-j}\xi, 2^{-j}\eta) \widehat{\psi^{(2)}}(2^{-k}\eta)\right|^2 d\xi d\eta \\
&\lesssim \int_{\substack{2^{j-1} \leq \sqrt{|\xi|^{2}+|\eta|^2} \leq 2^{j+1} \\ 2^{k-1} \leq |\eta| \leq 2^{k+1}}} d\xi d\eta \\
&\lesssim 2^{(j+k)(n+m)+km},
\end{align*}
which implies that \[\psi_{j,k}(x_{I}-\cdot,y_{J}-\cdot)\in L^2(\mathbb{R}^{n+m}).\]

For $0<p\leq 1$ and any open set $\Omega\subset\mathbb{R}^n\times\mathbb{R}^m$ of finite measure, Lemma \ref{lem:2.2} implies that
\begin{align*}
  &\frac{1}{{\vert \Omega \vert}^{{\frac{2}{p}-1}}}\sum \limits_{j',k'}\sum\limits_{I'\times J'\subseteq \Omega}\vert I'\vert \vert J'\vert  \vert \psi _{j,k}\ast \psi_{j',k'}(x_{I}-x_{I'},y_{J}-y_{J'})\vert ^{2}\\
    &\lesssim \frac{1}{{\vert \Omega \vert}^{{\frac{2}{p}-1}}}\Bigg(\sum \limits_{j'\geq k'}\sum\limits_{I'\times J'\subseteq \Omega}\vert I'\vert \vert J'\vert  \\
    &\quad\quad\times\Bigg(2^{-(\vert j-{j'}\vert+\vert k-{k'}\vert) K} {\frac{2^{-j' K}}{(2^{-j' }+\vert x_I-x_{I'}\vert )^{n+K}}}\cdot {\frac{2^{-k' K}}{(2^{-k' }+\vert y_J-y_{J'}\vert)^{m+K}}}\Bigg)^{2}\\
&\quad +\sum \limits_{j'< k'}\sum\limits_{I'\times J'\subseteq \Omega}\vert I'\vert \vert J'\vert  \\
    &\quad\quad\times\Bigg(2^{-(\vert j-{j'}\vert+\vert k-{k'}\vert) K} {\frac{2^{-j' K}}{(2^{-j' }+\vert x_I-x_{I'}\vert )^{n+K}}}\cdot {\frac{2^{-j' K}}{(2^{-j' }+\vert y_J-y_{J'}\vert)^{m+K}}}\Bigg)^{2}\Bigg).
\end{align*}

For any $x\in I'$ and $y\in J'$, we have
\begin{align}
  &\int_{I'\times J'} \Bigg( \frac{2^{-j'K}}{(2^{-j'} + |x_I - x_{I'}|)^{n+K}} \cdot{\frac{2^{-k' K}}{(2^{-k' }+\vert y_{J}-y_{J'}\vert)^{m+K}}}\Bigg)^{2}dxdy\label{eq:discrete}\\
    &\approx\int_{I'\times J'} \Bigg( \frac{2^{-j'K}}{(2^{-j'} + |x_I - x|)^{n+K}} \cdot{\frac{2^{-k' K}}{(2^{-k' }+\vert y_{J}-y\vert)^{m+K}}}\Bigg)^{2}dxdy.\notag
 \end{align}

Since $\Omega$ is an open set of finite Lebesgue measure, for $j'\geq k'$ part, there exist a dyadic rectangles $I'_0\times J'_0\subset \Omega$ with $\ell(I'_0)=2^{-j'_0}$ and $\ell(J'_0) = 2^{-(j'_0\wedge k'_0)}=2^{-k'_0}$ such that for every dyadic rectangle $I'\times J' \subset \Omega$ and, one has $\ell(I') \leq 2^{-j'_0}$, $\ell(J') \leq 2^{-k'_0}$, and $|\Omega| \geq 2^{-j'_0 n} 2^{- k'_0 m}$. By choosing $K$ sufficiently large and applying \eqref{eq:discrete}, it then follows that
\begin{align*}
  &\sum \limits_{j'\geq k'}\sum\limits_{I'\times J'\subseteq \Omega}\vert I'\vert \vert J'\vert  \\
    &	\quad\times\Bigg(2^{-(\vert j-{j'}\vert+\vert k-{k'}\vert) K} {\frac{2^{-j' K}}{(2^{-j' }+\vert x_I-x_{I'}\vert )^{n+K}}}\cdot {\frac{2^{-k' K}}{(2^{-k' }+\vert y_J-y_{J'}\vert)^{m+K}}}\Bigg)^{2}\\
&\lesssim\sum_{\substack{j'\geq k' \\ j'\geq j'_0,k'\geq k'_0 }} 	2^{-(\vert j-{j'}\vert+\vert k-{k'}\vert) 2K}\\
    & \quad\times\int_{\mathbb{R}^n\times\mathbb{R}^m}\Bigg({\frac{2^{-j' K}}{(2^{-j' }+
\vert x_{I}-x\vert )^{n+K}}}\cdot {\frac{2^{-k' K}}{(2^{-k' }+\vert y_{J}-y\vert)^{m+K}}}\Bigg) ^{2}dxdy\\
&\lesssim\sum_{\substack{j'\geq k' \\ j'\geq j'_0,k'\geq k'_0 }}  	2^{-(\vert j-{j'}\vert+\vert k-{k'}\vert) 2K}2^{(j'n+k'm)}\\
&\lesssim(2^{-j'_0n}2^{-k'_0m})^{{\frac{2}{p}-1}}.
\end{align*}	

The another case follows by entirely analogous arguments, and thus one concludes that
\begin{align*}
		&\Vert \psi_{j,k}(x_{I}-\cdot,x_{J}-\cdot) \Vert_{\mathrm{CMO}^{p}_{F}}\\
    &=\sup_{\Omega}\Bigg\lbrace\frac{1}{{\vert \Omega \vert}^{{\frac{2}{p}-1}}}
    \sum \limits_{j',k'}\sum
		\limits_{I'\times J'\subseteq \Omega}\vert I'\vert \vert J'\vert  
		\vert \psi _{j',k'}\ast \psi_{j,k}(x_{I}-x_{I'},y_{J}-y_{J'})
		\vert ^{2} \Bigg\rbrace^{1/2}\\
    &\lesssim 1.
	\end{align*}

\end{proof}

We now prove Theorem \ref{thm1.3}.

\begin{proof}[Proof of Theorem \ref{thm1.3}]

(a) Let $\left\{f_n\right\}_{n=1}^\infty$ be a sequence in $L^2(\mathbb{R}^{n+m})$ which is a Cauchy sequence with the $\mathcal{H}^p_F$ norm for $0<p\leq 1$, that is,
\[\|f_n-f_m\|_{\mathcal{H}_F^p}=\|S_{F}(f_n-f_m)\|_{L^p}\to 0\] as $n,m\to \infty$. Using Theorem \ref{thm1.2}, for every $g\in\mathrm{CMO}_F^p$,  we have that
\begin{align*}
\lim_{n,m\to\infty}|\langle f_n-f_m,g\rangle|
&\leq C\lim_{n,m\to\infty}\|f_n-f_m\|_{\mathcal{H}_F^p}\|g\|_{\mathrm{CMO}_F^p}=0.
\end{align*}
Therefore there exists a distribution $f\in(\mathrm{CMO}_F^p)'$ with
$$\langle f,g\rangle=\lim_{n\to\infty}\langle f_n,g\rangle.$$

(b) Assume that $\left\{f_n\right\}_{n=1}^\infty$ is a Cauchy sequence in $L^2(\mathbb{R}^{n+m})$  with the $\mathcal{H}^p_F$ norm for $0<p\leq 1$. By (a) and Fatou's lemma, we obtain
\begin{align*}
&\lim_{n\to\infty}\left\|f_n-f\right\|_{H_F^p}\\
&=\lim_{n\to\infty}\Big\| \Big(\sum \limits_{j,k}\sum \limits_{I,J} \vert \psi_{j,k}*\left (f_n-f\right )(x_I,y_J)\vert^2\chi_I
\chi_J\Big) ^{1/2}\Big\|_{L^p}\\
&=\lim_{n\to\infty}\Big\| \Big(\sum \limits_{j,k}\sum \limits_{I,J} \vert\lim_{m\to\infty} \psi_{j,k}*(f_n-f_m)(x_I,y_J)\vert^2\chi_I
\chi_J\Big) ^{1/2}\Big\|_{L^p}\\
&\leq\lim_{n\to\infty}\mathop{\underline{\lim}}\limits_{m\to\infty}\Big\| \Big(\sum \limits_{j,k}\sum \limits_{I,J} \vert \psi_{j,k}*(f_n-f_m)(x_I,y_J)\vert^2\chi_I
\chi_J\Big) ^{1/2}\Big\|_{L^p}\\
&=\lim_{n\to\infty}\mathop{\underline{\lim}}\limits_{m\to\infty}\|f_n-f_m\|_{\mathcal{H}_F^p}\\
&=0.
\end{align*}

(c) We first prove that $\sum \limits_{j,k}\sum \limits_{I,J}
\vert I\vert \vert J\vert \psi_{j,k}(x-x_I, y- y_J)
 \psi _{j,k}*f(x_I, y_J)$ is a linear functional on $\mathrm{CMO}_F^p$.
For each $g\in\mathrm{CMO}_F^p$ and $f\in H_F^p$, following the proof of Theorem \ref{thm1.2}, we have
\begin{align*}
&\Big\vert\Big\langle \sum \limits_{j,k}\sum \limits_{I,J}
\vert I\vert \vert J\vert \psi_{j,k}(\cdot-x_I, \cdot- y_J)
 \psi _{j,k}*f(x_I, y_J),g\Big\rangle\Big\vert\\
&\leq\sum \limits_{j,k}\sum \limits_{I,J}
\vert I\vert \vert J\vert |\psi_{j,k}*g(x_I, y_J)||
 \psi _{j,k}*f(x_I, y_J)|\\
 &\leq C\left(\int_{\mathbb{R}^n\times\mathbb{R}^m}(S_F(f)(x,y))^p dxdy\right)^{1/p}\|g\|_{\mathrm{CMO}_F^p}\\
&\lesssim \|f\|_{H_F^p}\|g\|_{\mathrm{CMO}_F^p}\\
&<\infty.
\end{align*}

It follows from the proof of Theorem \ref{thm1.2} that
\begin{align*}
&\lim_{n\to\infty}\Big\vert\Big\langle\sum \limits_{j,k}\sum \limits_{I,J}
\vert I\vert \vert J\vert \psi_{j,k}(\cdot-x_I, \cdot- y_J)
 \psi _{j,k}*f(x_I, y_J)-f_n,g\Big\rangle\Big\vert\\
&\leq\lim_{n\to\infty}\sum \limits_{j,k}\sum \limits_{I,J}
\vert I\vert \vert J\vert |\psi_{j,k}\ast g(x_I, y_J)||
 \psi _{j,k}*(f-f_n)(x_I, y_J)|\\
 &\leq \lim_{n\to\infty}C\left(\int_{\mathbb{R}^n\times\mathbb{R}^m}(S_F(f-f_n)(x,y))^p dxdy\right)^{1/p}\|g\|_{\mathrm{CMO}_F^p}\\
&\lesssim \lim_{n\to\infty}\|f-f_n\|_{H_F^p}\|g\|_{\mathrm{CMO}_F^p}\\
&=0.
\end{align*}
This implies that
\[\sum \limits_{j,k}\sum \limits_{I,J}
\vert I\vert \vert J\vert \psi_{j,k}(x-x_I, y- y_J)
 \psi _{j,k}*f(x_I, y_J)
\]
is also the weak limit of the sequence ${f_n}$.
Therefore, by the uniqueness of the limit, $f$ coincides with this discrete representation in the sense of distributions.
\end{proof}

The following proposition gives that the new flag Hardy spaces $ H_{F,new}^p(\mathbb{R}^n \times \mathbb{R}^m)$ in Definition \ref{def:newfh} is well defined.

\begin{prop} Let $0 < p \leq 1$ and let $\psi_{j,k}$ be as in \eqref{psi}. If $f$ has the following decomposition $$f(x,y)=\sum \limits_{j,k}\sum \limits_{I,J}
\vert I\vert \vert J\vert\lambda_{j,k,I,J}{ \psi}_{j,k}(x-x_I, y- y_J),\quad \lambda_{j,k,I,J}\in\mathbb{R}$$
with
\[\Big\| \Big( \sum \limits_{j,k}\sum \limits_{I,J} |\lambda_{j,k,I,J}|^2 \chi_{I\times J} \Big)^{1/2} \Big\|_{L^p} < \infty,\]
then
\[ f \in (\mathrm{CMO}_F^p)'(\mathbb{R}^n\times \mathbb{R}^m).\]
\end{prop}

\begin{proof} For $0<p\leq 1$ and $ g \in \mathrm{CMO}_F^p(\mathbb{R}^n\times \mathbb{R}^m)$, it follows from the proof of Theorem \ref{thm1.2} that we have
\begin{align*}
&\Big\vert\Big\langle \sum \limits_{j,k}\sum \limits_{I,J}
\vert I\vert \vert J\vert\lambda_{j,k,I,J}{ \psi}_{j,k}(\cdot-x_I, \cdot- y_J)
, g  \Big\rangle\Big\vert\\
&= \Big\vert \sum \limits_{j,k}\sum \limits_{I,J}
\vert I\vert \vert J\vert\lambda_{j,k,I,J}{ \psi}_{j,k}*g(x_I, y_J)\Big\vert\\
&\leq C \Big\| \Big( \sum \limits_{j,k}\sum \limits_{I,J} |\lambda_{j,k,I,J}|^2 \chi_{I\times J} \Big)^{1/2} \Big\|_{L^p}
\|g\|_{\mathrm{CMO}_{F}^p}\\
&< \infty.
\end{align*}

Hence, $f \in (\mathrm{CMO}_F^p)'(\mathbb{R}^n\times \mathbb{R}^m)$.
\end{proof}

Finally we prove Theorem \ref{thm1.4}.
\begin{proof}[Proof of Theorem \ref{thm1.4}]
	
We first prove that $H_{F,new}^p\subset \overline{L^2\cap H^p_{F}}$. For $f\in H^p_{F,new}$,  we have  $f\in (\mathrm{CMO}_F^p)'$ and the following discrete wavelet-type decomposition:
$$f(x,y)=\sum \limits_{j,k}\sum \limits_{I,J}
\vert I\vert \vert J\vert\lambda_{j,k,I,J}{ \psi}_{j,k}(x-x_I, y- y_J), \quad (x,y)\in \mathbb{R}^{n}\times\mathbb{R}^{m},$$
where
\[\Big\| \Big( \sum \limits_{j,k}\sum \limits_{I,J} |\lambda_{j,k,I,J}|^2 \chi_{I\times J} \Big)^{1/2} \Big\|_{L^p} < \infty.
\]

For $L, M, r \in \mathbb{N}$, define the index set
\[
W_{L,M,r} = \bigl\{ (j,k,I,J) : |j| \leq L,\; |k| \leq M,\; I\times J \subset B(0,r) \bigr\},
\]
where $B(0,r) \subset \mathbb{R}^{n+m}$ denotes the ball centered at the origin with radius $r$.
Set
\[
f_{L,M,r}(x,y) = \sum_{(j,k,I,J) \in W_{L,M,r}} |I|\,|J| \;
\lambda_{j,k,I,J} \; \psi_{j,k}(x - x_I,\, y - y_J).
\]
For any fixed $L$, $M$, and $r$, the function $f_{L,M,r}$ belongs to $L^2(\mathbb{R}^{n+m})$.

We now show that $f_{L,M,r}\in H^p_{F}$ for $0<p\leq 1$. From the definition of the discrete Littlewood-Paley-Stein square function \eqref{eq4}, it follows by a direct calculation that for $(x,y)\in \mathbb{R}^{n}\times\mathbb{R}^{m}$,
\begin{align*}
S_{F}(f_{L,M,r})(x,y)&=\Big(\sum\limits_{j',k'}\sum\limits_{I',J'} \Big\vert \sum \limits_{(j,k,I,J)\in W_{L,M,r}} \vert I\vert \vert J\vert \lambda_{j,k,I,J}\\
&\hspace{1.0cm} \times\psi_{j',k'}\ast { \psi}_{j,k}(x_{I'}-x_I,y_{J'}-y_J)\Big\vert^2\chi_{I'}(x)
\chi_{J'}(y) \Big) ^{1/2}
=:A^\frac{1}{2}.
\end{align*}

By the almost orthogonality lemma, Lemma \ref{lem:2.2}, we deduce that
\begin{align*}
&\sum \limits_{(j,k,I,J)\in W_{L,M,r}} \vert I\vert \vert J\vert\vert\lambda_{j,k,I,J}\psi_{j',k'}\ast { \psi}_{j,k}(x_{I'}-x_I,y_{J'}-y_J)\vert\chi_{I'}(x)\chi_{J'}(y)\\
&\leq C  \sum \limits_{{k}\leq {j}}\sum \limits_{(j,k,I,J)\in W_{L,M,r}}   2^{-(\vert j-{j'}\vert+\vert k-{k'}\vert) K}\vert I\vert\vert
J\vert {\frac{2^{-j K}}{(2^{-j }+
\vert x_I-x_{I^\prime }\vert )^{n+K}}}\\
&\quad \times
 {\frac{2^{-k K}}{(2^{-k }+\vert y_J-y_{J^\prime}\vert)^{m+K}}}|\lambda_{j,k,I,J}|\chi_{I'\times J'}(x,y)\\
&\quad + C\sum_{{k}> {j}} \sum\limits_{(j,k,I,J)\in W_{L,M,r}}
2^{-(\vert j-{j'}\vert+\vert k-{k'}\vert) K}\vert I\vert\vert
J\vert {\frac{2^{-j K}}{(2^{-j }+\vert x_I-x_{I^\prime }\vert )^{n+K}}}\\
&\quad \times {\frac{2^{-j K}}{(2^{-j }+\vert y_J-y_{J^\prime}\vert )^{m+K}}}|\lambda_{j,k,I,J}|\chi_{I'\times J'}(x,y).
\end{align*}

\noindent\textbf{Claim 3:} There exists a constant $\gamma$ with
$0<\max\lbrace \frac{n}{n+K},\frac{m}{m+K}\rbrace<\gamma<p\leq1$ such that the following pointwise estimates hold:
for fixed $k\leq j$,
\begin{align*}
&\sum\limits_{(j,k,I,J)\in W_{L,M,r}} \vert I\vert\vert
J\vert {\frac{2^{-j K}}{(2^{-j }+
\vert x-x_{I}\vert )^{n+K}}}
\cdot {\frac{2^{-k K}}{(2^{-k }+\vert y-y_{J}\vert)^{m+K}}}|\lambda_{j,k,I,J}|\\
&\leq C\Big(M_S\Big(\sum\limits_{(j,k,I,J)\in W_{L,M,r}} |\lambda_{j,k,I,J}|^\gamma\chi_{I\times J} \Big)(x,y)\Big)^{1/\gamma}
\end{align*}
and for fixed $k>j$
\begin{align*}
&\sum\limits_{(j,k,I,J)\in W_{L,M,r}}
\vert I\vert\vert J \vert {\frac{2^{-j K}}{(2^{-j }+\vert x-x_{I}\vert )^{n+K}}}
\cdot {\frac{2^{-j K}}{(2^{-j }+\vert y-y_{J}\vert )^{m+K}}}|\lambda_{j,k,I,J}|\\
&\leq C\Big(M \Big(\sum\limits_{(j,k,I,J)\in W_{L,M,r}} |\lambda_{j,k,I,J}|^\gamma\chi_{I\times J} \Big)(x,y)\Big)^{1/\gamma},
\end{align*}
where $M_S$ is the strong maximal operator defined in \eqref{eqMS},
and $M$ is the classical Hardy-Littlewood maximal operator defined by
\[
M(f)(x,y)=\sup_{Q}\frac{1}{|Q|}\int_{(x,y)\in Q}|f(u,v)|\,dudv,
\]
where the supremum is taken over all cubes $Q$.

Applying Claim 3 and the Cauchy-Schwarz inequality, we obtain
\begin{align*}
A&=\sum \limits_{j',k'}\sum \limits_{I',J'} \Big|\sum \limits_{(j,k,I,J)\in W_{L,M,r}} \vert I\vert \vert J\vert \lambda_{j,k,I,J}\psi_{j',k'}\ast { \psi}_{j,k}(x_I'-x_I,y_J'-y_J)\Big|^2\chi_{I'\times J'}(x,y)\\
&\lesssim  \sum \limits_{j',k'}\sum \limits_{I',J'}\chi_{I'\times J'}(x,y)  \\
&\quad \Bigg( \sum \limits_{|j|<L,|k|<M}  \sum \limits_{{k}\leq {j}}2^{-\vert j-{j^\prime }\vert K }2^{-\vert k-{k^\prime }\vert K} \Big(M_S\Big(\sum\limits_{(j,k,I,J)\in W_{L,M,r}} |\lambda_{j,k,I,J}|^\gamma\chi_{I\times J}\Big)(x,y) \Big)^\frac{1}{\gamma}\\
&\quad +  \sum \limits_{|j|<L,|k|<M}  \sum \limits_{{k}> {j}} 2^{-\vert j-{j^\prime }\vert K }2^{-\vert k-{k^\prime }\vert K}\Big(M\Big(\sum\limits_{(j,k,I,J)\in W_{L,M,r}} |\lambda_{j,k,I,J}|^\gamma\chi_{I\times J}\Big)(x,y) \Big)^\frac{1}{\gamma}\Bigg)^2\\
&\leq  \sum \limits_{j',k'}\sum \limits_{I',J'}\chi_{I'\times J'}(x,y)  \\
&\quad  \Bigg( \Big(\sum \limits_{|j|<L,|k|<M}\sum \limits_{{k}\leq {j}}2^{-\vert j-{j^\prime }\vert K }2^{-\vert k-{k^\prime }\vert K}\Big)^\frac{1}{2}\\
&\quad\times\Big(\sum \limits_{|j|<L,|k|<M}\sum \limits_{{k}\leq {j}}2^{-\vert j-{j^\prime }\vert K }2^{-\vert k-{k^\prime }\vert K}\Big(M_S\Big(\sum\limits_{(j,k,I,J)\in W_{L,M,r}} |\lambda_{j,k,I,J}|^\gamma\chi_{I\times J}\Big)(x,y) \Big)^\frac{2}{\gamma}\Big)^\frac{1}{2}\\
&\quad+    \Big(\sum \limits_{|j|<L,|k|<M}\sum \limits_{{k}> {j}} 2^{-\vert j-{j^\prime }\vert K }2^{-\vert k-{k^\prime }\vert K}\Big)^\frac{1}{2}  \\
&\quad \times \Big(\sum \limits_{|j|<L,|k|<M}\sum \limits_{{k}> {j}} 2^{-\vert j-{j^\prime }\vert K }2^{-\vert k-{k^\prime }\vert K}\Big(M\Big(\sum\limits_{(j,k,I,J)\in W_{L,M,r}} |\lambda_{j,k,I,J}|^\gamma\chi_{I\times J}\Big)(x,y) \Big)^\frac{2}{\gamma}\Big)^\frac{1}{2}\Bigg)^2.
\end{align*}

Note that
$$\sup_{j',k'}\sum_{j,k=-\infty}^{\infty} 2^{-\vert j-{j^\prime }\vert K }2^{-\vert k-{k^\prime }\vert K}<\infty \quad \text{and}\ \sup_{j,k}\sum_{j',k'=-\infty}^{\infty} 2^{-\vert j-{j^\prime }\vert K }2^{-\vert k-{k^\prime }\vert K}<\infty.$$

The above term is bounded by a positive constant multiple of the following term
\begin{align*}
&\sum \limits_{j',k'}\sum \limits_{I',J'}\chi_{I'\times J'}(x,y)  \\
&\quad\Bigg(   \Big(\sum \limits_{|j|<L,|k|<M}\sum \limits_{{k}\leq {j}}2^{-\vert j-{j^\prime }\vert K }2^{-\vert k-{k^\prime }\vert K}\Big(M_S\Big(\sum\limits_{(j,k,I,J)\in W_{L,M,r}} |\lambda_{j,k,I,J}|^\gamma\chi_{I\times J}\Big)(x,y) \Big)^\frac{2}{\gamma}\Big)^\frac{1}{2}\\
&\quad +\Big(\sum \limits_{|j|<L,|k|<M}\sum \limits_{{k}> {j}} 2^{-\vert j-{j^\prime }\vert K }2^{-\vert k-{k^\prime }\vert K}\Big(M\Big(\sum\limits_{(j,k,I,J)\in W_{L,M,r}} |\lambda_{j,k,I,J}|^\gamma\chi_{I\times J}\Big)(x,y) \Big)^\frac{2}{\gamma}\Big)^\frac{1}{2}\Bigg)^2\\
&\lesssim  \sum \limits_{|j|<L,|k|<M}\sum \limits_{{k}\leq {j}}\sum \limits_{j',k'}2^{-\vert j-{j^\prime }\vert K }2^{-\vert k-{k^\prime }\vert K}\Big(M_S\Big(\sum\limits_{(j,k,I,J)\in W_{L,M,r}} |\lambda_{j,k,I,J}|^\gamma\chi_{I\times J}\Big)(x,y) \Big)^\frac{2}{\gamma}\\
&\quad+\sum \limits_{|j|<L,|k|<M}\sum \limits_{{k}> {j}} \sum \limits_{j',k'}2^{-\vert j-{j^\prime }\vert K }2^{-\vert k-{k^\prime }\vert K}\Big(M\Big(\sum\limits_{(j,k,I,J)\in W_{L,M,r}} |\lambda_{j,k,I,J}|^\gamma\chi_{I\times J}\Big)(x,y) \Big)^\frac{2}{\gamma}\\
&\lesssim  \sum \limits_{|j|<L,|k|<M}\sum \limits_{{k}\leq {j}}\Big(M_S\Big(\sum\limits_{(j,k,I,J)\in W_{L,M,r}} |\lambda_{j,k,I,J}|^\gamma\chi_{I\times J}\Big)(x,y) \Big)^\frac{2}{\gamma}\\
&\quad +\sum \limits_{|j|<L,|k|<M}\sum \limits_{{k}> {j}} \Big(M\Big(\sum\limits_{(j,k,I,J)\in W_{L,M,r}} |\lambda_{j,k,I,J}|^\gamma\chi_{I\times J}\Big)(x,y) \Big)^\frac{2}{\gamma}.
\end{align*}

Recall the Fefferman-Stein vector-valued maximal function inequalities in \cite[p. 412]{LG} and \cite[p. 463]{St}:
for $1<p<\infty$ and $1<q<\infty$, the following estimates hold
\begin{align*}
\Big\| \Big(\sum_{i\in\mathbb{Z}} M^q(f_i)\Big)^\frac{1}{q} \Big\|_{L^p}\lesssim \Big\| \Big(\sum_{i\in\mathbb{Z}} f^q_i\Big)^\frac{1}{q} \Big\|_{L^p},\quad
\Big\| \Big(\sum_{i\in\mathbb{Z}} M_S^q(f_i)\Big)^\frac{1}{q} \Big\|_{L^p}\lesssim \Big\| \Big(\sum_{i\in\mathbb{Z}} f^q_i\Big)^\frac{1}{q} \Big\|_{L^p}.
\end{align*}

By virtue of the Fefferman-Stein vector-valued maximal function inequalities, we have
\begin{align*}
&\|f_{L,M,r}\|^p_{H^p_{F}}
=\Big\|S_{F}(f_{L,M,r})\Big\|^p_{L^p}\\
&\lesssim \Big\|\Big(\sum \limits_{|j|<L,|k|<M}\sum \limits_{{k}\leq {j}}\Big(M_S\Big(\sum\limits_{(j,k,I,J)\in W_{L,M,r}} |\lambda_{j,k,I,J}|^\gamma\chi_{I\times J}\Big)\Big)^\frac{2}{\gamma}\Big)^\frac{1}{2}\Big\|_{L^p}^p\\
&\quad +\Big\|\Big(\sum \limits_{|j|<L,|k|<M}\sum \limits_{{k}> {j}} \Big(M\Big(\sum\limits_{(j,k,I,J)\in W_{L,M,r}} |\lambda_{j,k,I,J}|^\gamma\chi_{I\times J}\Big) \Big)^\frac{2}{\gamma}\Big)^\frac{1}{2}\Big\|_{L^p}^p\\
&=\Big\|\Big(\sum \limits_{|j|<L,|k|<M}\Big(M_S\Big(\sum\limits_{(j,k,I,J)\in W_{L,M,r}} |\lambda_{j,k,I,J}|^\gamma\chi_{I\times J}\Big) \Big)^\frac{2}{\gamma}\Big)^\frac{\gamma}{2}\Big\|_{L^{\frac{p}{\gamma}}}^{\frac{p}{\gamma}}\\
&\quad +\Big\|\Big(\sum \limits_{|j|<L,|k|<M} \Big(M\Big(\sum\limits_{(j,k,I,J)\in W_{L,M,r}} |\lambda_{j,k,I,J}|^\gamma\chi_{I\times J}\Big) \Big)^\frac{2}{\gamma}\Big)^\frac{\gamma}{2}\Big\|_{L^{\frac{p}{\gamma}}}^{\frac{p}{\gamma}}\\
&\lesssim  \Big\|\Big(\sum \limits_{|j|<L,|k|<M}\sum\limits_{(j,k,I,J)\in W_{L,M,r}} |\lambda_{j,k,I,J}|^2\chi_{I\times J}\Big)^\frac{1}{2}\Big\|_{L^{p}}^{p}\\
&<\infty.
\end{align*}

This implies that $f_{L,M,r}\in L^2\cap H_{F}^p$. To show that $f\in \overline{L^2\cap H_{F}^p}$, we need prove that \[\lim_{{L,M,r},{L',M',r'}\to\infty}\|f_{L,M,r}-f_{L',M',r'}\|_{H_F^p}=0.\]
Indeed, by the similar method as above, we have
\begin{align*}
\|f_{L,M,r}-f_{L',M',r'}\|_{H_F^p}\lesssim\Big\Vert\Big(\sum_{(j,k,I,J)\in W_{L,M,r} \bigtriangleup W_{L',M',r'}}|\lambda_{j,k,I,J}|^2\chi_{I\times J}\Big)^{1/2}\Big\Vert_{L^p}\to 0,
\end{align*}
as ${L,M,r},{L',M',r'}\to\infty$, where $E\triangle F$ denotes the symmetric difference of the sets $E$ and $F$.
Thus $f\in \overline{L^2\cap H_{F}^p}$, which means that $H_{F,new}^p\subset \overline{L^2\cap H_{F}^p}$.
The converse inclusion $\overline{L^2\cap H_{F}^p}\subset H_{F,new}^p$ is easily from Theorem \ref{thm1.3}.

We now turn to the proof of Claim 3.

\noindent\textbf{Proof of Claim 3:}
For fixed $j$ and $k$, we set
$$A_0=\{I: \ell(I)=2^{-j},\,\, |x-x_{I}|\leq 2^{-j}\},$$
$$B_0= \{J: \ell(J)=2^{-(j\wedge k)},\,\, |y-y_{J}|\leq 2^{-k}\},$$
and for $\ell\ge 1$, $i\geq 1$, we set
$$A_\ell=\{I: \ell(I)=2^{-j},\,\, 2^{\ell-j-1}<|x-x_{I}|\leq 2^{\ell-j}\},$$
$$B_i=\{J: \ell(J)=2^{-(j\wedge k)},\,\, 2^{i-k-1}<|y-y_{J}|\leq 2^{i-k}\}.$$

For $k\leq j$, we have
\begin{align*}
&\sum\limits_{(j,k,I,J)\in W_{L,M,r}} \vert I\vert\vert
J\vert {\frac{2^{-j K}}{(2^{-j }+
\vert x-x_{I }\vert )^{n+K}}}
\cdot {\frac{2^{-k K}}{(2^{-k }+\vert y-y_{J}\vert)^{m+K}}}|\lambda_{j,k,I,J}|\\
&\lesssim  \sum\limits_{\ell, i\ge 0} 2^{-\ell (n+K)}2^{-i(m+K)}
\sum\limits_{I\in A_\ell, J\in B_i,(j,k,I,J)\in W_{L,M,r}}\vert \lambda_{j,k,I,J}\vert \\
& \leq  \sum\limits_{\ell, i\ge 0} 2^{-\ell (n+K)}2^{-i(m+K)}
\left(\sum\limits_{I\in A_\ell, J\in B_i,(j,k,I,J)\in W_{L,M,r}}\vert \lambda_{j,k,I,J}\vert^\gamma\right)^{1/{\gamma}}\\
&= \sum\limits_{\ell, i\ge 0} 2^{-\ell (n+K) -i(m+K)}\\
&\quad \times\left(\int_{\mathbb{R}^n\times\mathbb{R}^m}\sum\limits_{I\in A_\ell, J\in B_i,(j,k,I,J)\in W_{L,M,r}}|I|^{-1}|J|^{-1}\vert \lambda_{j,k,I,J}\vert^\gamma\chi_{I\times J}(x,y)dxdy\right)^{1/{\gamma}}\\
&\lesssim \sum\limits_{\ell, i\ge 0} 2^{-\ell (n+K-\frac{n}{\gamma})-i(m+K-\frac{m}{\gamma})}\\
&\quad \times\left(M_S\left(\sum\limits_{I\in A_\ell, J\in B_i,(j,k,I,J)\in W_{L,M,r}}\vert \lambda_{j,k,I,J}\vert^\gamma\chi_{I}\chi_{J}\right)(x,y)\right)^{1/{\gamma}}\\
& \leq C \left(M_S\left(\sum\limits_{(j,k,I,J)\in W_{L,M,r}}\vert \lambda_{j,k,I,J}\vert^\gamma\chi_{I}\chi_{J}\right)(x,y)\right)^{1/{\gamma}},
\end{align*}
where the last inequality follows from the choice that $0<\max\lbrace\frac{n}{n+K},\frac{m}{m+K}\rbrace <\gamma <p \leq 1$
which can be done by choosing $K$ large enough.

The case $k>j$ follows similarly. This completes the proof of Claim 3.
\end{proof}


\begin{thebibliography}{99}

  \bibitem{CF1} S.-Y.A. Chang and R.A. Fefferman, Some recent developments in Fourier analysis and $H^p$-theory on product domains, \emph{Bull. Amer. Math. Soc. (N.S.)} {\bf 12} (1985), no. 1, 1--43.

  \bibitem{CF2} S.-Y.A. Chang and R.A. Fefferman, The Calder\'{o}n-Zygmund decomposition on product domains, \emph{Amer. J. Math.} {\bf 104} (1982), no. 3, 455--468.

  \bibitem{CF3} S.-Y.A. Chang and R.A. Fefferman, A continuous version of duality of $H\sp{1}$\ with BMO on the bidisc, \emph{Ann. of Math. (2)} {\bf 112} (1980), no. 1, 179--201.



  \bibitem{FS} C.L. Fefferman and E.M. Stein, $H\sp{p}$ spaces of several variables, \emph{Acta Math.} {\bf 129} (1972), no. 3-4, 137--193.

  \bibitem{F1} R.A. Fefferman, Multiparameter Fourier analysis, in {\it Beijing lectures in harmonic analysis (Beijing, 1984)}, 47--130, \emph{Ann. of Math. Stud.}, 112, Princeton Univ. Press, Princeton, NJ.

  \bibitem{F2} R.A. Fefferman, Harmonic analysis on product spaces, \emph{Ann. of Math. (2)} {\bf 126} (1987), 109--130.

  \bibitem{F3} R.A. Fefferman, Multiparameter Calder\'{o}n-Zygmund theory, in {\it Harmonic analysis and partial differential equations (Chicago, IL, 1996)}, 207--221, \emph{Chicago Lectures in Math.}, Univ. Chicago Press, Chicago, IL.



  \bibitem{LG}L. Grafakos, {\it Classical Fourier analysis}, second edition, \emph{Graduate Texts in Mathematics}, 249, Springer, New York, 2008.

  \bibitem{G}L. Grafakos, Modern Fourier analysis, second edition, \emph{Graduate Texts in Mathematics}, 250, Springer, New York, 2009.

  \bibitem{G1} P. G\l owacki, The Melin calculus for general homogeneous groups, \emph{Ark. Mat.} {\bf 45} (2007), no. 1, 31--48.

  \bibitem{G2} P. G\l owacki, Composition and $L^2$-boundedness of flag kernels, \emph{Colloq. Math.} {\bf 118} (2010), no. 2, 581--585.

  \bibitem{G3} P. G\l owacki, Correction to ``Composition and $L^2$-boundedness of flag kernels'', \emph{Colloq. Math.} {\bf 120} (2010), no. 2, 331.

  \bibitem{GS} R. Gundy and E.M. Stein, $H^p$ theory for the polydisk, \emph{Proc. Nat. Acad. Sci. USA.} {\bf 76} (1979), 1026--1029.





  \bibitem{HLS} Y. Han, G. Lu and E.T. Sawyer, Flag Hardy spaces and Marcinkiewicz multipliers on the Heisenberg group, \emph{Anal. PDE} {\bf 7} (2014), no. 7, 1465--1534.

  \bibitem{HLW} Y. Han, C. Lin and X. Wu, Boundedness of singular integrals with flag kernels on weighted flag Hardy spaces, \emph{Pacific J. Math.} {\bf 302} (2019), no. 2, 545--598.


  \bibitem{JMZ} B. Jessen, J. Marcinkiewicz, and A. Zygmund, Note on the differentiability of multiple integrals, \emph{Fundam.
  Math.} {\bf 25} (1935), 217--234.



  \bibitem{J1} J.L. Journ\'{e}, Calder\'{o}n-Zygmund operators on product spaces, \emph{Rev. Mat. Iberoamericana} {\bf 1} (1985), 55--92.


  \bibitem{MRS} D. M\"uller, F. Ricci, and E.M. Stein, Marcinkiewicz multipliers and multi-parameter structure on Heisenberg(-type) groups, I, \emph{Invent. Math.} {\bf 119} (1995), 119--233.

  \bibitem{MRS2} D. M\"uller, F. Ricci, and E.M. Stein, Marcinkiewicz multipliers and multi-parameter structure on Heisenberg(-type) groups,  II, \emph{Math. Z.} {\bf 221} (1996), 267-291.


  \bibitem{NRS} A. Nagel, F. Ricci, and E.M. Stein, Singular integrals with flag kernels and analysis on quadratic CR manifolds, \emph{J. Funct. Anal.} {\bf 181} (2001), 29--118.

  \bibitem{NRSW1} A. Nagel, F. Ricci, E.M. Stein and S. Wainger, Singular integrals with flag kernels on homogeneous groups, I, \emph{Rev. Mat. Iberoam.} {\bf 28} (2012), no. 3, 631--722.

  \bibitem{NRSW2} A. Nagel, F. Ricci, E.M. Stein and S. Wainger, Algebras of singular integral operators with kernels controlled by multiple norms, \emph{Mem. Amer. Math. Soc.} {\bf 256} (2018), no. 1230, vii+141 pp.

  \bibitem{P} J. Pipher, Journ\'{e}'s covering lemma and its extension to higher dimensions, \emph{Duke Math. J.} {\bf 53} (1986), 683--690.


  \bibitem{St} E.M. Stein, Harmonic analysis: real-variable methods, orthogonality, and oscillatory integrals, \emph{Princeton Mathematical Series Monographs in Harmonic Analysis}, 43 III, Princeton Univ. Press, Princeton, NJ, 1993.

  \bibitem{SW} E.M. Stein and G.L. Weiss, On the theory of harmonic functions of several variables. I. The theory of $H^{p}$-spaces, \emph{Acta Math.} {\bf 103} (1960), 25--62.

\end{thebibliography}
\end{document}